\documentclass[11pt]{amsart}

\usepackage[margin=1in]{geometry}
\usepackage[T1]{fontenc}
\usepackage{lmodern,amsmath,amssymb,amsthm,mathtools}
\usepackage{microtype,xcolor}
\usepackage[colorlinks=true,linkcolor=blue!55!black,citecolor=blue!55!black,urlcolor=blue!55!black]{hyperref}
\usepackage[noabbrev]{cleveref}

\newtheorem{theorem}{Theorem}[section]
\newtheorem{lemma}[theorem]{Lemma}
\newtheorem{proposition}[theorem]{Proposition}
\newtheorem{corollary}[theorem]{Corollary}
\theoremstyle{definition}
\newtheorem{example}[theorem]{Example}

\DeclareMathOperator{\reg}{reg}
\DeclareMathOperator{\supp}{supp}
\DeclareMathOperator{\Tor}{Tor}
\DeclareMathOperator{\Ext}{Ext}

\newcommand{\kk}{\mathbb K}
\newcommand{\NN}{\mathbb N}
\newcommand{\ZZ}{\mathbb Z}
\newcommand{\one}{\mathbf 1}
\newcommand{\cF}{\mathcal F}
\newcommand{\cC}{\mathcal C}
\newcommand{\cX}{\mathcal X}
\newcommand{\cK}{\mathcal K}
\newcommand{\cT}{\mathcal T}
\newcommand{\HH}{\widetilde H}
\newcommand{\mm}{\mathfrak m}
\newcommand{\pp}{\mathfrak p}
\newcommand{\doi}[1]{\href{https://doi.org/#1}{doi:\nolinkurl{#1}}}

\title[Powers of Facet Ideals of Forests]{Regularity and Linear Quotients of Powers of Facet Ideals of Simplicial Forests}
\author{Mohammed Rafiq Namiq}
\address{Department of Mathematics, College of Science, University of Sulaimani, Sulaimani, Kurdistan Region, Iraq.}
\email{mohammed.namiq@univsul.edu.iq}

\begin{document}
	\hypersetup{
		pdftitle={Regularity and Linear Quotients of Powers of Facet Ideals of Simplicial Forests},
		pdfauthor={Mohammed Rafiq Namiq},
		pdfsubject={Combinatorial commutative algebra},
		pdfkeywords={Simplicial forests, facet ideals, symbolic powers, regularity, linear quotients}
	}
	\raggedbottom
	\begin{abstract}
		Let $I$ be the facet ideal of a finite nonempty simplicial forest on $n$ vertices, with largest facet size $D$, and put $r=\operatorname{reg}I$. Over any field, for all $s\ge1$, we prove
		\[
		I^s=\overline{I^s}=I^{(s)},\qquad
		\operatorname{reg}I^{s}
		\le sD+\min\{s,n+1\}(r-D)\le sr.
		\]
		Equality $\operatorname{reg}I^s=sr$ for every $s\ge1$ holds precisely when $I$ has a degree resolution. We characterize componentwise linearity through linear quotients of some, equivalently every, positive power. In each dimension at least two, we construct a pure simplicial tree connected in codimension one whose facet ideal satisfies $\operatorname{reg}I^s>(s-1)D+r$ for every $s\geq2$.
	\end{abstract}

	\maketitle
	
	\section{Introduction}\label{sec:1}
	
	Let $\Delta$ be a finite simplicial complex with facet family $\cF=\cF(\Delta)$, and set $V=\bigcup_{F\in\cF}F$. Let $S=\kk[x_v:v\in V]$. The \emph{facet ideal} of $\Delta$ is $I=I(\Delta)=(x_F:F\in\cF)$, where $x_F=\prod_{v\in F}x_v$ \cite{Faridi}. A facet is a \emph{leaf} if it is the sole facet or if it has a joint, a different facet $H$ such that $F\cap G\subseteq F\cap H$ for every $G\ne F$. A \emph{simplicial forest} is a complex for which every nonempty subfamily of facets has a leaf. A connected simplicial forest is a \emph{simplicial tree}. We call a forest nonempty when it has at least one facet. The family $\{\varnothing\}$ defines the unit ideal and is treated separately when necessary. An isolated vertex of the complex is itself a singleton facet. Variables outside the union of the facets can also be adjoined to the polynomial ring. Such polynomial extension preserves regularity, as explained in Section~\ref{sec:2}.
	
	Throughout, $n=|V|$, $D=\max_{F\in\cF}|F|$, and $r=\reg I$. A \emph{degree resolution} of a nonzero monomial ideal means that its regularity equals the largest degree of a minimal monomial generator \cite[Definition~3.1]{NamiqDegree}. Thus $I$ has a degree resolution exactly when $r=D$, including the case of generators of different degrees.
	
	A vertex cover is a set meeting every facet. If $C$ ranges over inclusion-minimal vertex covers, then $I^{(s)}=\bigcap_C\pp_C^s$, where $\pp_C=(x_v:v\in C)$. For a simplicial forest, Section~\ref{sec:2} proves $I^s=I^{(s)}$ by packing along good leaves, whose existence in nonempty forests is due to Herzog, Hibi, Trung, and Zheng \cite[Corollary~3.4]{HHTZ}.
	
	Under the same forest hypothesis, the cover ideal $J=J(\Delta)=\bigcap_{F\in\cF}\pp_F$ satisfies $J^s=J^{(s)}$. For $J$, this is the ideal-theoretic consequence of standard gradedness of the vertex cover algebra of a forest \cite[Corollaries~1.6 and~3.3]{HHTZ}. Both ordinary--symbolic equalities are verified in Lean. They imply that $I$ and $J$ are normal ideals, with
	\[
	I^s=\overline{I^s}=I^{(s)},\qquad J^s=\overline{J^s}=J^{(s)} \qquad(s\geq1),
	\]
	where a bar denotes integral closure. The integral-closure assertion is established after Proposition~\ref{prop:5.3}.
	
	\begin{samepage}
		\begin{theorem}\label{thm:1}
			Let $I$ be the facet ideal of a finite nonempty simplicial forest. Over any field and for every integer $s\geq1$,
			\[
			\reg I^s=\reg I^{(s)}\leq s\reg I.
			\]
			Equality in the upper bound for every $s\geq1$ is equivalent to a degree resolution of $I$. In that case the common regularity is $sD$.
		\end{theorem}
	\end{samepage}
	
	The refinement in Corollary~\ref{cor:4.3} shows that equality for infinitely many exponents, or for a single exponent $s\geq n+2$, has the same consequence. Equality at the square alone can occur when $r>D$. Corollary~\ref{cor:4.2} gives linear resolutions of truncations and linear powers of $I_{\geq r}$. The refinement also gives the limit $\reg(I^s)/s\to D$. Proposition~\ref{prop:4.4} proves the forest case of the bound involving Krull dimension in \cite{HienTrung}.
	
	Another main result characterizes componentwise linearity in terms of linear quotients of powers. For the facet ideal $I$ of a finite nonempty simplicial forest, the following conditions are equivalent over any field (Theorem~\ref{thm:5.1} and Corollary~\ref{cor:5.2}):
	\begin{enumerate}
		\item $I$ is componentwise linear.
		\item $I$ has linear quotients.
		\item $I^s$ has linear quotients for every $s\geq1$.
		\item $I^s$ is componentwise linear for some $s\geq1$.
		\item For some $s\geq1$, every facet size $d$ gives a degree component $(I^s)_{\langle sd\rangle}$ with first syzygies generated in degree $sd+1$.
		\item $I^s$ has linear quotients for some $s\geq1$.
	\end{enumerate}
	The six conditions remain equivalent when ordinary powers $I^s$ are replaced by symbolic powers $I^{(s)}$.
	
	The regularity of ordinary powers of homogeneous ideals is eventually linear \cite{CHT,Kodiyalam}. For edge ideals, Fr\"oberg's theorem characterizes $2$-linear resolutions by chordality of the complementary graph \cite{Froberg}. Such ideals retain the expected regularity under ordinary powers \cite{HHZ2004} and under symbolic powers \cite{AhmedNamiqCoChordal}. Simplicial forests are the clique complexes of strongly chordal graphs \cite{HHMTZ}. The facet ideal in that description is generated by maximal cliques, whose sizes need not be equal. For arbitrary nonzero proper squarefree monomial ideals $L$, Hien and Trung give the estimate $\reg L^{(s)}\leq (s-1)\delta(L)+\dim(S/L)+1$, where $\delta(L)=\lim_{t\to\infty}\reg L^{(t)}/t$ \cite[Corollary~2.4]{HienTrung}. For related results on simplicial forests and their resolutions, see \cite{CaboaraFaridiSelinger,EreyFaridi,FaridiSCM,Zheng}. Kumar and Kumar proposed the bound $(s-1)D+\reg I$ for a $d$-dimensional simplicial tree connected in codimension one, with $D=d+1$ \cite[Conjecture~4.10]{KK}. Example~\ref{ex:6.2} gives a pure counterexample in each dimension $d\geq2$, with strict inequality for every $s\geq2$.
	
	Section~\ref{sec:2} compares the homology of a Takayama degree complex with cohomology on the facet set and identifies homogeneous pieces of local cohomology with reduced cohomology of signed degree complexes. Section~\ref{sec:3} bounds cohomology in the presence of requirements on the selected facets. Section~\ref{sec:4} combines reductions in multidegree and power exponent with finite localization of minimal free resolutions to bound regularity. Section~\ref{sec:5} gives the linear quotient and first syzygy criteria. Proposition~\ref{prop:5.3} treats powers of cover ideals. Related results on cover ideals and squarefree powers appear in \cite{BKK,DasRoySaha,HaVanTuyl2022,KamberiNavarraQureshi,NambiNavarraQureshiVeer}.
	
	\section{Degree complexes on the facet set}\label{sec:2}
	
	For the packing, facet-requirement, and power-regularity arguments in Sections 2--4, assume that $\Delta$ is a finite nonempty simplicial forest. The local cohomology comparisons use the hypotheses stated in their propositions.
	
	\subsection*{Grading and augmented degrees}
	
	Write $\one_U$ for the incidence vector of $U\subseteq V$, and $|a|=\sum_v a_v$ for $a\in\ZZ^V$. We use minimal multigraded free resolutions of finitely generated nonnegatively multigraded modules. If $S(-a)$ occurs in homological degree $i$, its contribution to regularity is $|a|-i$. Equivalently,
	\[
	\reg M=\max\{\,|a|-i:\Tor_i^S(M,\kk)_a\ne0\,\}.
	\]
	Indeed, at each stage choose homogeneous lifts of a basis modulo $\mm=(x_v:v\in V)$ in the current syzygy. They generate it by induction on total degree, and their minimality makes the next differential zero modulo $\mm$. The shifts therefore give precisely the Tor degrees. Noetherianity gives finite covers at every step. The variable Koszul resolution of $\kk$ gives zero Tor beyond $n$, so the minimal resolution terminates. In any multigraded free resolution a nonzero Tor component requires a term of the same shift and index after tensoring with $\kk$. Together with the minimal resolution, this shows that $\reg M$ is the least achievable upper bound on the shift weights among graded free resolutions. We set $\reg 0=-\infty$. For a nonzero proper homogeneous ideal $L\subseteq\mm$, appending $S$ in front of its minimal resolution gives a minimal resolution of $S/L$, so $\reg L=\reg(S/L)+1$. In particular, $\reg S=0$ and the ideal $S$ is handled as a free module.
	
	For $0\to A\to B\to C\to0$ the graded Tor sequence gives
	\[
	\reg B\leq\max\{\reg A,\reg C\},\qquad
	\reg A\leq\max\{\reg B,\reg C+1\},\qquad
	\reg C\leq\max\{\reg B,\reg A-1\}.
	\]
	For example, a nonzero Tor class of $A$ in index $i$ either maps nontrivially to that of $B$ or lifts from that of $C$ in index $i+1$. The other two estimates use the neighbouring terms in the same sequence. Polynomial extension preserves minimality and shifts. If a variable $y$ acts injectively on $M$, reducing a minimal resolution modulo $y$ also preserves its shifts, with original total degrees counted. Exactness after reduction follows from the two-term resolution of $S/(y)$, which gives $\Tor_1^S(S/(y),M)=0$ and zero higher Tor. The reduced resolution remains minimal.
	
	All simplicial (co)homology has coefficients in $\kk$. The augmented chain group in degree $q$ has the oriented faces of size $q+1$ as basis, with signs induced by a fixed vertex order. Thus the complex $\{\varnothing\}$ has a single nonzero reduced group, in degree $-1$. The void complex has no faces and all its groups vanish. All groups below $-1$ vanish. Over a field reduced cohomology is dual to reduced homology. A cone with an apex vertex is acyclic by the chain contraction that adjoins the apex on faces missing it. The augmented Mayer--Vietoris sequence follows from the short exact sequence of chains for intersection, direct sum, and union, with maps $(i,-i)$ and addition. This sequence applies also to an intersection consisting of just the empty face.
	
	For a complex $A$ on a nonempty finite ground set $V$, put $A^\vee=\{U\subseteq V:V\setminus U\notin A\}$. Combinatorial Alexander duality \cite{BT} reads $\HH_q(A)\cong\HH^{n-q-3}(A^\vee)$. For the degree shift, consider the quotient of the augmented chains of the full simplex by those of $A$. In degree $q+1$ it has the nonfaces of size $q+2$ as basis. Complementation identifies its differential with the coboundary in degree $n-q-3$, after multiplying the basis element at $F$ by $(-1)^{\sum_{v\in F}\#\{w\in V:w<v\}}$. The two deletion positions on complementary faces sum to the position of the deleted vertex in $V$, which gives the sign identity. The augmented simplex is acyclic, so the relative homology in degree $q+1$ is $\HH_q(A)$. The same chain description treats the zero terms and the degree $-1$ cases.
	
	We use the finite homological nerve theorem for simplicial covers. When the union has vertices, ignore subcomplexes with no vertices and assume that every intersection with a vertex has trivial reduced homology. For each nonempty chain face, the indices of cover members containing it form a nonempty simplex. In the double complex of chains of intersections the horizontal differential deletes cover indices and the vertical differential is the simplicial boundary. Augmenting horizontally to the chains of the union is exact, by the simplex on the indices containing each chain face. Taking vertical homology instead leaves a single row in degree zero with one coefficient for each intersection having a vertex. Its boundary is the nerve boundary. The two computations of total homology identify the homology of union and nerve, compatibly with degree-zero augmentation. Intersections without a vertex give zero ordinary chain groups in this argument. For a nonempty index family whose geometric union is empty, in the applications below the augmented union and nerve both consist solely of the empty face, which is checked separately.
	
	\subsection*{Forest traces and the localized membership test}
	
	A \emph{special cycle} has distinct vertices $v_1,\ldots,v_\ell$ and facets $F_1,\ldots,F_\ell$, with $\ell\geq3$ and $F_i\cap\{v_1,\ldots,v_\ell\}=\{v_i,v_{i+1}\}$, cyclically. It is an induced cycle of length $2\ell$ in the bipartite incidence graph. A forest cannot contain it. In the subfamily of the cycle facets, each facet would need a joint containing both incident cycle vertices, since its two neighbouring facets contain one apiece. No such joint exists. Deleting vertices or facet nodes preserves absence of induced cycles of length at least six. We use the nest point theorem for this incidence property \cite{BraultBaron,HHTZ}. It gives a vertex whose incident traces are linearly ordered by inclusion, and applies even when traces are comparable. Applying it to the transposed incidence matrix of a subfamily yields a good leaf, a facet whose intersections with the other facets are nested. In particular a nonempty incomparable facet family without special cycles is a forest. Reversing successive leaf deletions also gives a \emph{join tree} on the facets. Attach each deleted leaf to a joint, or to any remaining facet when its intersections are empty. When a leaf contains a vertex shared with the remaining family, its joint contains that vertex. It follows inductively that the facets containing each vertex form a connected subtree.
	
	For localization, write $S_U=S[x_v^{-1}:v\in U]$. In a variable ideal power $\pp_C^s$, a monomial belongs exactly when its total exponent on $C$ is at least $s$. Localization commutes with the finite intersection defining $I^{(s)}$, and $\pp_CS_U=S_U$ if $C\cap U\ne\varnothing$. Otherwise the exponent test is unchanged by multiplying by an allowed denominator. Consequently
	\begin{equation}\label{eq:1}
		x^a\in I^{(s)}S_U\quad\Longleftrightarrow\quad
		\sum_{v\in C} a_v\geq s\quad\text{for every minimal cover } C\text{ disjoint from }U
		\qquad(a\in\NN^V).
	\end{equation}
	
	A nonnegative integral capacity vector $a$ admits a packing of at least $s$ facets of a forest, with repetitions, provided $a(C)=\sum_{v\in C}a_v\geq s$ for each minimal cover. A packing uses each vertex $v$ at most $a_v$ times. An empty facet supplies $s$ copies directly and gives $I=S$. For nonempty facets, induct on the number of facets, choosing a good leaf $F$ and setting $m=\min_{v\in F}a_v$ and $a'=a-m\one_F$. If a minimal cover $C'$ of the deletion meets $F$, it meets it in just one vertex. The nested traces on $F$ give nested incident facet families for its vertices, so one of two such vertices in $C'$ would be redundant. Since $C'$ covers the full forest and contains a minimal cover, $a'(C')=a(C')-m\geq s-m$. If $C'$ misses $F$, choose $v\in F$ with $a_v=m$. Then $C'\cup\{v\}$ covers the full forest and
	\[
	a'(C')=a(C')=a(C'\cup\{v\})-m\geq s-m.
	\]
	When $s>m$, induction supplies $s-m$ facets in the deletion under capacities $a'$, and we add $m$ copies of $F$. When $s\leq m$, take $s$ copies of $F$ directly. The empty deletion family has the empty cover, so it cannot have a positive residual demand. Equality of powers is immediate for the unit ideal. Otherwise the packing criterion and \cref{eq:1} at $U=\varnothing$ give $I^{(s)}\subseteq I^s$. A product of $s$ facets has weight at least $s$ on each cover, giving the reverse inclusion.
	
	Following Takayama \cite{Takayama}, for $a\in\NN^V$ let $\Gamma_a(L)=\{U\subseteq V:x^a\notin LS_U\}$ for a monomial ideal $L$. For $b\in\NN$ set
	\[
	\cT\notin\cK(a,b)\quad\Longleftrightarrow\quad
	\bigcup_{F\in\cT}F=V
	\quad\text{and}\quad
	x^a\mid x_{F_1}\cdots x_{F_b}\text{ for }F_1,\ldots,F_b\in\cT .
	\]
	Here and below factors can repeat, and the product with no factors is $1$. Both definitions give downward closed families.
	
	\begin{lemma}\label{lem:2.1}
		Let $\cT\subseteq\cF$ and $a\in\NN^V$. If $a\leq\sum_{F\in\cT}u_F\one_F$ with $u_F\geq0$ real, there are $m_F\in\NN$ with $a\leq\sum_{F\in\cT}m_F\one_F$ and $\sum_Fm_F\leq\sum_Fu_F$.
	\end{lemma}
	\begin{proof}
		Induct on the support $W=\supp a$. The zero vector needs no factors. Otherwise the traces on $W$ cover $W$. Choose a nest point $v$ and a facet $F_*$ with largest trace through $v$, and put $c=a_v$. Since $\sum_{F\ni v}u_F\geq c$, take weights successively from the facets through $v$ to obtain
		\[
		0\leq t_F\leq u_F,\qquad \sum_F t_F=c,\qquad t_F=0\ \text{if }v\notin F.
		\]
		The supported traces are contained in $F_*\cap W$, so the part removed contributes at most $c\one_{F_*}$ on $W$. The residual weights satisfy
		\[
		\sum_F(u_F-t_F)\one_F\geq(a-c\one_{F_*})_+.
		\]
		This demand has smaller support because its $v$-coordinate is zero. Induction gives integral weights for the residual demand with mass at most $\sum_Fu_F-c$. Add $c$ copies of $F_*$ to cover $a$ with mass at most $\sum_Fu_F$.
	\end{proof}
	
	\begin{lemma}\label{lem:2.2}
		Assume $V$ is nonempty. For $a\in\NN^V$, $s\geq1$, and every integer $q$,
		\[
		\HH_q\bigl(\Gamma_a(I^{(s)})\bigr)
		\cong \HH^{n-q-3}\bigl(\cK(a,s-1)\bigr).
		\]
	\end{lemma}
	\begin{proof}
		Let $A$ be the vertex by facet incidence matrix, and consider
		\[
		P=\{u\in\mathbb R_{\geq0}^{\cF}:\textstyle\sum_Fu_F=s\},\qquad
		P_v=\{u\in P:(Au)_v\leq a_v\},\qquad
		E=\{u\in P:Au>a\}.
		\]
		For $U\subseteq V$, the localized membership test identifies the dual faces by
		\[
		U\in\Gamma_a(I^{(s)})^\vee
		\quad\Longleftrightarrow\quad x^a\in I^{(s)}S_{V\setminus U}
		\quad\Longleftrightarrow\quad\bigcap_{v\in U}P_v\ne\varnothing .
		\]
		The first equivalence is the definition of the dual complex. For the second, membership and equality of powers give an integral product witness with $(Au)_v\leq a_v$ for $v\in U$. Conversely, any point $u$ in the intersection and any minimal cover $C\subseteq U$ satisfy
		\[
		\sum_{v\in C} a_v\geq \sum_{v\in C}(Au)_v
		=\sum_F u_F|C\cap F|\geq s.
		\]
		By \cref{eq:1}, these inequalities give localized membership. Taking the empty intersection to be $P$ identifies the dual complex with the nerve of the sections.
		
		Their union is $P\setminus E$. For its homology one can apply the finite closed convex nerve theorem \cite{BauerKerberRollRolle}. For the simplicial argument, cut $P$ by the equality hyperplanes. Each section is a union of cells of the resulting polytopal complex. Triangulate the polytopal complex by taking the simplex spanned by the barycentres of the faces in each chain of nonempty faces. This makes each section and each intersection a subcomplex. Each nonempty geometric intersection is convex and hence acyclic. The finite homological nerve argument above applies, using the classical simplicial--singular comparison and homotopy invariance for these geometric realizations.
		
		The union of the faces of $P$ disjoint from $E$ is a deformation retract of $P\setminus E$. Process the faces meeting $E$ in decreasing dimension. For such a positive-dimensional face $Q$, relative openness gives $z\in E\cap\operatorname{relint}(Q)$. Let $r_z(u)$ be the radial endpoint on $\partial Q$ for $u\in Q\setminus E$. Radial projection is continuous there, and
		\[
		u\longmapsto(1-t)u+t r_z(u),\qquad 0\leq t\leq 1,
		\]
		stays in $Q\setminus E$ and fixes $\partial Q\setminus E$. Indeed, a point of $E$ farther along the ray would put $u$ between that point and $z$, contrary to convexity. At each step the current space is the union of the unprocessed faces with $E$ removed. Every proper coface of $Q$ meets $E$ and has already been processed, so each other remaining face meets $Q$ only in $\partial Q$. Extend the homotopy by the identity on the other faces. The pieces are closed in the current space and the maps agree on overlaps, so the extension is continuous. At $t=1$ the image of $Q\setminus E$ lies in the union of its proper faces, which are still present. A point face meeting $E$ contributes no point to the complement. The final union is fixed throughout, so the successive homotopies give the deformation retraction.
		
		For a nonempty subfamily $\cT$, let $P_{\cT}$ be the coefficient face cut out by $u_F=0$ for $F\notin\cT$. A point in $P_{\cT}\cap E$ shows that $\cT$ covers $V$. Scaling the point down slightly yields weak demand inequalities with total mass less than $s$. Lemma~\ref{lem:2.1} gives integral weights of mass at most $s-1$. Repeat a facet of $\cT$ to reach exactly $s-1$ factors. Conversely, given a covering subfamily and such a product, add one unit of weight distributed positively on $\cT$. Every vertex receives a strict increase, giving a point of $P_{\cT}\cap E$. Thus the faces disjoint from $E$ are indexed by $\cK(a,s-1)$. This includes the empty coefficient face, since the empty subfamily cannot cover $V$.
		
		If $P\setminus E$ is empty, the nerve and $\cK(a,s-1)$ both consist of the empty face. Otherwise both have vertices, and the nerve comparison and the deformation retraction identify their reduced cohomology in all degrees. Alexander duality gives the asserted isomorphism.
	\end{proof}
	
	\subsection*{Local cohomology and signed Takayama complexes}
	
	The variable \v{C}ech complex connects Takayama degree complexes with conventional local cohomology. We make this comparison for signed multidegrees as well, including the degree used in Example~\ref{ex:6.1}.
	
	\begin{samepage}
		\begin{proposition}\label{prop:2.3}
			For $S=\kk[x_v:v\in V]$ on a finite set and any $S$-module $M$, the variable \v{C}ech complex with terms
			\[
			C^i(M)=\bigoplus_{|U|=i} M\otimes_S S_U
			\]
			and alternating localization differential computes $H^i_{\mm}(M)$, defined by $\varinjlim_t\Ext_S^i(S/\mm^t,M)$.
		\end{proposition}
	\end{samepage}
	\begin{proof}
		For $t\geq1$, let $J_t=(x_v^t:v\in V)$. The filtrations are cofinal by the monomial pigeonhole bound
		\[
		\mm^{n(t-1)+1}\subseteq J_t\subseteq\mm^t.
		\]
		Ext is contravariant in the quotient argument, so either filtration gives the same direct limit. In index $|U|$ the Koszul complex for $J_t$ has a summand $S(-t\one_U)$. For $d\in\NN^V$, the supported subsets in multidegree $d$ are precisely $U\subseteq\{v:d_v\geq t\}$. The differential multiplies by the power of the deleted variable, so on monomial bases it is the signed boundary of a simplex, with the empty set in position zero. If the simplex has a vertex it is acyclic. Otherwise the line in position zero maps by the augmentation to the corresponding quotient component. The complex and quotient both vanish for $d\notin\NN^V$. This proves exactness of the resolution.
		
		Write $q_U=\prod_{v\in U}x_v$. For $t'\geq t$, the map of Koszul complexes is given on the $U$-summand by
		\[
		S(-t'\one_U)\xrightarrow{\ q_U^{t'-t}\ } S(-t\one_U).
		\]
		The boundary terms agree since $x_v^{t'}q_{U\setminus\{v\}}^{t'-t}=x_v^t q_U^{t'-t}$. In degree zero this is the identity of $S$, so it lifts the canonical quotient map $S/J_{t'}\to S/J_t$. Projective resolution comparison then identifies the induced Hom cohomology maps with the transition maps of Ext. On the Hom component for $U$, the transition from $t$ to $t'$ is multiplication by $q_U^{t'-t}$.
		
		Send $m$ in this Hom component at stage $t$ to $m/q_U^t$. This respects the transitions, and the powers of $q_U$ are cofinal among monomial denominators in $U$, so every fraction occurs. Equal fractions have equal numerators after clearing denominators and multiplying by an allowed denominator that divides some power of $q_U$. Thus they agree at a common later stage, which may be chosen for all summands since there are finitely many. The Hom coboundary from $U\setminus\{v\}$ to $U$ has the deletion sign and the cancellation
		\[
		\frac{x_v^t m}{q_U^t}=\frac{m}{q_{U\setminus\{v\}}^t}
		\quad\text{in }M\otimes_S S_U.
		\]
		This is exactly the localization map with the specified sign. Hence the Hom colimit is the variable \v{C}ech complex, and exactness of filtered direct limits of modules identifies its cohomology with the direct limit of the Ext groups.
	\end{proof}
	
	\begin{proposition}\label{prop:2.4}
		Let $J=I(\Delta)^{(s)}$ for $s\geq1$. For $a\in\ZZ^V$ put $G=\{v:a_v<0\}$, $p=a^+$ and $b=a^-$, so $a=p-b$. Define a complex on $V\setminus G$ by
		\[
		\Gamma_a(J)=\{F\subseteq V\setminus G:G\cup F\in\Gamma_p(J)\}.
		\]
		For each $i\geq0$ there is a vector-space isomorphism
		\[
		H^i_{\mm}(S/J)_a\cong \HH^{i-|G|-1}(\Gamma_a(J)).
		\]
		This includes the void link, the case of a link with just the empty face, and all vanishing indices.
	\end{proposition}
	\begin{proof}
		The \v{C}ech term for $U$ inverts monomials supported in $U$. A nonzero homogeneous fraction of degree $a$ requires $G\subseteq U$ and is a scalar multiple of the Laurent class of $x^p/x^b$. That class survives exactly when $x^p$ survives because $x^b$ is invertible. Thus the surviving indices are
		\[
		U=G\cup F,\qquad F\in\Gamma_a(J).
		\]
		
		We identify the resulting cohomology with an actual homogeneous subspace in Proposition~\ref{prop:2.3}. In a component where $x^p$ survives, take the coefficient of $x^{p+c}$ in a polynomial representative $f$ of the numerator of $f/x^c$. The coefficient is independent of the representative because $J$ is monomial and $x^{p+c}\in J$ would kill the class of $x^p$. If $f/x^c=f'/x^{c'}$, clearing denominators and multiplying by a further allowed monomial gives
		\[
		x^d(x^{c'}f-x^c f')\in J
		\]
		for some $d$ supported in $U$. The coefficient in degree $p+c+c'+d$ must vanish, since that monomial would otherwise kill $x^p$. This gives the same coefficient for both fractions. The same calculation with common denominators gives linearity and compatibility with restriction when the target monomial survives. When it vanishes, both the target projection and the restriction of the projected source class are zero.
		
		For the signed projection, in components inverting $G$ multiply first by $x^b$, extract the coefficient in degree $p$, and use it on $x^p/x^b$. In components missing $G$ the projection is zero. These maps retract the homogeneous inclusions. To check restriction from a component missing $G$ to one inverting $G$, choose a negative variable $v$ missing from the source inversion set. For a source fraction $f/x^c$, we have $c_v=p_v=0$ and $b_v>0$. Thus the coefficient of $x^{p+c}$ in $x^b f$ is zero. When both components invert $G$, compatibility follows from the nonnegative calculation. Monomial fractions are finite sums of homogeneous terms, so the localizations and the \v{C}ech differential carry the $\ZZ^V$-grading. The inclusion and projection accordingly identify the required homogeneous component of conventional local cohomology.
		
		In the signed strand, each restriction between surviving terms preserves the normalized Laurent basis element. For a restriction from $U\setminus\{v\}$ to $U=G\cup F$, the source vanishes when $v\in G$. For $v\in F$, the \v{C}ech sign differs from the simplicial sign by $(-1)^{\#\{g\in G:g<v\}}$. Rescale the coefficient at $F$ by
		\[
		(-1)^{\sum_{v\in F}\#\{g\in G:g<v\}} .
		\]
		The ratio of the rescalings at $F$ and $F\setminus\{v\}$ cancels the sign difference. This identifies the signed strand with augmented cochains in reduced degree $i-|G|-1$. For $i<|G|$ every term vanishes, and for $i=|G|$ the possible surviving index is the empty face. The void link gives zero in every degree, and above $|V|$ there are no \v{C}ech summands. Thus the formula holds in every index.
	\end{proof}
	
	\section{Facet requirements and a regularity estimate}\label{sec:3}
	
	For $X\subseteq V$, write $\cC(X)=\{F\in\cF:X\subseteq F\}$. For a list $\cX=(X_1,\ldots,X_k)$, define $\cK(a,b;\cX)$ by excluding precisely the subfamilies excluded from $\cK(a,b)$ that also meet every $\cC(X_i)$. The empty list recovers $\cK(a,b)$.
	
	\begin{lemma}\label{lem:3.1}
		Assume every $X_i$ is contained in a facet. For any integer $j$,
		\[
		\HH^j\bigl(\cK(0,0;\cX)\bigr)\ne0
		\quad\Longrightarrow\quad
		n-j-1\leq r+\sum_i(r-|X_i|).
		\]
	\end{lemma}
	
	\begin{proof}
		If $V=\varnothing$, then $r=0$, every requirement is empty, and nonvanishing implies $j\geq-1$. Suppose $V\ne\varnothing$. Each facet monomial is a minimal generator, so
		\[
		|X_i|\leq D\leq r.
		\]
		Discard empty $X_i$, repeated families $\cC(X_i)$, and any family containing another one strictly. A covering subfamily is nonempty, and meeting a smaller family implies meeting every family that contains it. Thus these deletions preserve $\cK(0,0;\cX)$ and can only decrease the claimed bound.
		
		Index the retained requirements by $1,\ldots,k$. For each $F\in\cF$, enlarge it to
		\[
		F^+=F\cup\{y_i:F\in\cC(X_i)\},
		\qquad L=(x_{F^+}:F\in\cF),
		\]
		where the $y_i$ are fresh variables. We prove by induction on $k$, uniformly over the starting forest, that
		\begin{equation}\label{eq:2}
			\reg L\leq r+\sum_i(r-|X_i|+1).
		\end{equation}
		The enlarged facets are incomparable because their restrictions to $V$ are incomparable. Suppose that a special cycle first appears on adding $y_i$. Deleting $y_i$ from the cycle gives an induced path in the previous incidence graph,
		\[
		F_0,v_1,F_1,\ldots,v_\ell,F_\ell,
		\qquad \ell\geq2,\qquad X_i\subseteq F_0\cap F_\ell.
		\]
		Here each facet node is indexed by its original facet. An interior facet containing $X_i$ would give a chord to $y_i$. Choose $x\in X_i$ missed by an interior facet. Its adjacency to both endpoints of the induced path forces it off the path. Take a maximal consecutive interval of facets omitting $x$ that contains this interior facet. The facets immediately before and after it contain $x$. Joining them through $x$ closes an induced cycle of length at least six in the previous graph, a contradiction. Hence the enlarged facets form a forest.
		
		For $k=0$ the bound \cref{eq:2} is immediate. For $k>0$, the incidence graph on the markers and the facet labels is the transpose of the incidence graph of the incomparable families $\cC(X_i)$. It has no special cycles by the preceding argument. Choose a good leaf among these families and put it last, writing $X=X_k$. The intersections $\cC(X_i)\cap\cC(X)$ for $i<k$ are nested and proper in $\cC(X)$, so choose
		\[
		F_*\in\cC(X)\setminus\bigcup_{i<k}\cC(X_i).
		\]
		The earlier marker supports on facets of $\cC(X)$ are also nested. If two supports were incomparable, taking one marker from each difference would give incomparable intersections with $\cC(X)$.
		
		In a join tree, $\cC(X)$ is a nonempty intersection of the subtrees for the vertices of $X$, hence itself a subtree. Put $U_0=\bigcup_{F\in\cC(X)}F$. An exterior facet meets $U_0$ only in its nearest facet in the subtree, since every vertex shared with a subtree facet persists along their join tree path. Incomparability therefore gives each exterior facet a vertex outside $U_0$.
		
		If exterior facets exist, take a minimal subset of $X$ contained in none of them. If it contained three distinct vertices, minimality would supply three exterior facets, each missing one of those vertices and containing the other two. They would form a special cycle. Thus we can write the minimal subset as $\{w_1,w_2\}$, allowing repetition for a singleton. If there are no exterior facets, choose $w_1=w_2\in X$.
		
		Keep the incidence graph on exterior facets, vertices outside $U_0$, and earlier markers. For each component, the union of its exterior facets omits at least one of $w_1,w_2$. If the vertices coincide, every exterior facet misses that vertex. If they are distinct, a component meeting both would give a shortest path from $w_1$ to $w_2$ through the retained graph. Its length is at least four because no exterior facet contains both. The path together with $w_1,F_*,w_2$ is an induced cycle. The facet $F_*$ contains the endpoints and omits all vertices outside $U_0$ and all earlier markers, which rules out chords through $F_*$.
		
		Assign each component to a group $i\in\{1,2\}$ whose vertex $w_i$ it misses, and write $\mathcal E_i$ for the resulting exterior facet family. Every earlier marker occurs outside $\cC(X)$ by incomparability, and all its exterior occurrences lie in a single component. Assign it to that component's group. With $U_i=\bigcup_{F\in\cC(X)\cup\mathcal E_i}F$, we have
		\[
		\{F\in\cF:F\subseteq U_i\}=\cC(X)\cup\mathcal E_i.
		\]
		Indeed, an omitted exterior facet has a vertex outside $U_0$, and all exterior facets containing that vertex lie in the same component. Consequently every marker assigned to group $i$ retains all its occurrences on this induced restriction.
		
		Work in the ring without the final marker $y=y_k$. Let $J_i$ be generated by the already enlarged exterior facets in group $i$, and set $J=J_1+J_2$. Let $B$ be generated by the monomials on $\cC(X)$ with the factor $x_X$ removed. Before adjoining $y$ the ideal is $J+x_XB$, and after adjoining it we have $L=J+y x_XB$, with extension understood. Set
		\[
		Q_i=J_i:x_X,\qquad Q=Q_1+Q_2=J:x_X,\qquad M=(Q+B)/Q.
		\]
		A monomial belongs to a sum of monomial ideals precisely when it belongs to a summand, giving the equality for $Q$. The colon generators of $Q_i$ are the generators of $J_i$ divided by their gcd with $x_X$. As these quotients and the generators of $B$ omit all variables in $X$, we can compute $Q_i$ and $B$ in the smaller ring and extend them as needed.
		
		For any ideals $J,A$ in a polynomial ring without $y$, the constant and linear coefficients give an isomorphism
		\[
		\frac{J+yA}{y(J+yA)}
		\cong J\oplus\bigl((J+A)/J\bigr)(-1).
		\]
		The constant coefficient belongs to $J$ and each higher coefficient to $J+A$. Every pair of residue coefficients has a representative of degree at most one in $y$. The kernel consists of polynomials with zero constant coefficient and linear coefficient in $J$. Dividing them by $y$ gives exactly the elements of $J+yA$. For $A=x_X B$, the multiplication map
		\[
		B\longrightarrow (J+x_XB)/J,\qquad f\longmapsto x_X f+J
		\]
		has kernel $B\cap Q$. Since $B/(B\cap Q)\cong M$, this gives the exact sequence
		\[
		0\longrightarrow J\longrightarrow J+x_XB\longrightarrow M(-|X|)\longrightarrow0,
		\]
		where the last term is extended from the ring without the variables in $X$. Reducing by the regular variable $y$ and using this sequence gives
		\begin{align*}
			\reg L &= \max\{\reg J,\ |X|+1+\reg M\}\\
			&\leq \max\{\reg(J+x_XB),\ |X|+1+\reg M\}.
		\end{align*}
		The first equality follows from coefficient splitting, and the inequality from the preceding short exact sequence.
		
		For $i=1,2$, let $B_i$ be obtained from $B$ by deleting the markers of the other group, and put $M_i=(Q_i+B_i)/Q_i$. We claim $B=B_1\cap B_2$. Each full generator is divisible by both its truncations. Conversely, if a monomial is divisible by one truncated generator from each group, choose the corresponding full generator with smaller marker support. Its original variables and the markers of its own group occur in its tested truncation. Its other markers occur in the other tested truncation by nesting. This full generator therefore divides the monomial.
		
		Use the degreewise tensor $(M_1\odot M_2)_a=(M_1)_a\otimes_\kk(M_2)_a$, on which a monomial acts on both factors and a polynomial acts by linear extension. The membership tests give a multigraded isomorphism $M\cong M_1\odot M_2$. On both sides the surviving degrees are precisely those of monomials in $B_1\cap B_2$ that lie in neither $Q_i$. Send each monomial basis element to the tensor of its two copies. Both polynomial module structures carry it to the corresponding basis element when the target degree survives, and kill it otherwise.
		
		The tensor in each degree is exact over $\kk$. For free shifts in degrees $d,e$, the diagonal tensor has a single free shift in degree $d\vee e$, the coordinatewise maximum. It has one line in each degree dominating both shifts, with the usual monomial transitions. The signed total complex of two free resolutions resolves the diagonal product, since in each multidegree the tensor of the vector space resolutions is exact in positive total degrees and gives the tensor of their homology in degree zero. This follows by splitting each complex into its homology and contractible summands. The output shift in position $i+j$ has weight
		\[
		|d\vee e|-(i+j)\leq (|d|-i)+(|e|-j),
		\qquad\text{so}\qquad \reg M\leq\reg M_1+\reg M_2.
		\]
		If a factor vanishes, the diagonal product is zero.
		
		For $L_i=J_i+x_XB_i$, apply the coefficient isomorphism at $w_i$, which is absent from $J_i$. The linear slice of $L_i/w_i L_i$ is the extension of $M_i$ shifted up by $|X|$. Indeed, the multiplication quotient calculation uses $x_{X\setminus\{w_i\}}$ over the ring omitting $w_i$, with polynomial extension over those coordinates of $X\setminus\{w_i\}$ and a further shift of one for $w_i$. The underlying induced facet ideal on $U_i$ has regularity at most $r$. Keep only the degrees supported on $U_i$ in a multigraded resolution of $I$. Evaluation in these degrees preserves exactness, and each free summand either vanishes or keeps its shift over the smaller ring. By monomial divisibility the retained generators are exactly the induced ones. If $T_i$ is the set of earlier marker indices assigned to group $i$, adjoining their markers to the induced facets gives $L_i$. Induction now gives
		\[
		|X|+\reg M_i\leq\reg L_i
		\leq r+\sum_{h\in T_i}(r-|X_h|+1).
		\]
		Together with the diagonal bound and the partition of the earlier markers, this yields
		\[
		|X|+1+\reg M\leq 2r-|X|+1+\sum_{h<k}(r-|X_h|+1).
		\]
		Induction also bounds $\reg(J+x_XB)$ by $r+\sum_{h<k}(r-|X_h|+1)$. Since $|X|\leq r$, this is at most the right-hand side of \cref{eq:2}, which is exactly the preceding estimate. This proves \cref{eq:2}, including the case of an empty exterior group, for which $J_i=0$.
		
		Let $V'$ be the enlarged vertex set, with $N=|V'|=n+k$. The simplices on $V'\setminus F^+$ have a common vertex precisely when the corresponding enlarged facets fail to cover $V'$. Covering $V'$ requires the original facets to cover $V$ and, for each $i$, at least one of them to contain $X_i$ and hence supply the marker $y_i$. This identifies the nerve with $\cK(0,0;\cX)$. The union $B'$ of the simplices is the Alexander dual of the complex of subsets containing no enlarged facet. Intersections with vertices are simplices, so the finite nerve comparison applies when the union has vertices. Otherwise both augmented complexes consist only of the empty face. By the nerve comparison and field duality,
		\[
		\HH^j(\cK(0,0;\cX))\ne0\quad\Longrightarrow\quad\HH_j(B')\ne0.
		\]
		
		Over the enlarged ring $S'=\kk[x_v:v\in V']$, the variable Koszul complex of $L$ computes $\Tor^{S'}(L,\kk)$. In multidegree $\one_{V'}$, its basis in homological degree $p$ is indexed by
		\[
		\{T\subseteq V': |T|=p,\ x_{V'\setminus T}\in L\}
		=\{T\in B':|T|=p\}.
		\]
		The differential is the signed simplicial boundary in the monomial bases. Koszul degree $p$ corresponds to reduced degree $p-1$, so the nonzero group in degree $j$ yields
		\[
		n+k-(j+1)\leq\reg L\leq r+\sum_i(r-|X_i|+1)
		\]
		by the Tor description of regularity and \cref{eq:2}. Cancelling $k$ proves the estimate for the retained requirements, and hence for the original list.
	\end{proof}
	
	\section{The power bound and its consequences}\label{sec:4}
	
	We extend the cohomological estimate of Lemma~\ref{lem:3.1} to arbitrary nonnegative multidegrees and product lengths. The resulting bound controls the regularity of powers and yields criteria for equality and linearity of truncations.
	
	\begin{theorem}\label{thm:4.1}
		Let $a\in\NN^V$, $b\geq0$, and let $\cX$ be a list of subsets each contained in a facet. If $\HH^j(\cK(a,b;\cX))\ne0$, then
		\[
		|a|+n-j-1\leq
		(b+1)r+\sum_i(r-|X_i|)
		-(b-\min\{b,|\supp a|\})(r-D).
		\]
	\end{theorem}
	
	\begin{proof}
		We argue by strong induction on $b$, uniformly in $a$, $\cX$, and $j$. Write the right side as
		\[
		r+\sum_i(r-|X_i|)+bD+\min\{b,|\supp a|\}(r-D).
		\]
		If $V=\varnothing$, nonvanishing requires $j\geq-1$, so the left side is at most zero and the bound is nonnegative. For $V\ne\varnothing$, every covering family is nonempty. If $a=0$, such a family supplies a product of any length, and Lemma~\ref{lem:3.1} applies. If some $a_v>b$, every product of $b$ facets falls short at $v$, so the complex is a full simplex and its reduced cohomology vanishes. These cases also cover $b=0$.
		
		For the remaining case, take a nest point $v$ of the traces on $\supp a$. Write $c=a_v$ and list the distinct traces through $v$ in increasing order.
		\[
		1\leq c\leq b,\qquad
		Y_1\subsetneq\cdots\subsetneq Y_m,\qquad
		a_i=(a-c\one_{Y_i})_+.
		\]
		A product meeting $a$ uses at least $c$ factors through $v$. Choose $c$ of them and replace them by copies of one with largest trace $Y_i$, which can only increase the exponents on $\supp a$. Removing those copies leaves $b-c$ factors meeting $a_i$, and the subfamily meets $\cC(Y_i)$. Conversely, a product of $b-c$ factors meeting $a_i$ extends to one meeting $a$ by taking $c$ copies of a facet in the subfamily containing $Y_i$.
		
		Set
		\[
		A_i=\cK(0,0;(Y_i)),\qquad B_i=\cK(a_i,b-c;\cX),\qquad L_i=A_i\cup B_i.
		\]
		A subfamily is a nonface of $\cK(a,b;\cX)$ precisely when it is a nonface of both $A_i$ and $B_i$ for some $i$. The two tests use the same covering condition, and the old requirements remain in the test for $B_i$. Thus $\cK(a,b;\cX)=\bigcap_i L_i$. The $A_i$ increase as the families $\cC(Y_i)$ decrease, while the $B_i$ decrease as the demands $a_i$ decrease. For $i>1$, let $L_{<i}=\bigcap_{h<i}L_h$. Distributivity gives
		\[
		L_{<i}\cup L_i=\bigcap_{h<i}(A_i\cup B_h)=A_i\cup B_{i-1}.
		\]
		Apply augmented Mayer--Vietoris to $L_{<i}$ and $L_i$. The relevant segment is
		\[
		\HH^j(L_{<i})\oplus\HH^j(L_i)
		\longrightarrow \HH^j(L_{<i}\cap L_i)
		\longrightarrow \HH^{j+1}(A_i\cup B_{i-1}).
		\]
		If both groups from the two pieces in degree $j$ vanish, the last map is injective. Iterating when the earlier intersection has a nonzero group gives nonvanishing either in some $L_i$ in degree $j$ or in some $A_i\cup B_{i-1}$ in degree $j+1$. Equivalently, for some $\delta\in\{0,1\}$ and $i>\delta$,
		\[
		\HH^{j+\delta}(\cK(a_{i-\delta},b-c;\cX,Y_i))\ne0.
		\]
		
		Write $a'=a_{i-\delta}$. Since $|a|-|a'|\leq c|Y_{i-\delta}|$ and $|Y_{i-\delta}|+\delta\leq |Y_i|$, the extra requirement and the lost demand contribute at most
		\[
		(r-|Y_i|)+|a|-|a'|+\delta
		\leq r+(c-1)|Y_{i-\delta}|
		\leq r+(c-1)D.
		\]
		Apply induction at product length $b-c$ with the additional requirement $Y_i$. Adding the lost demand and the degree correction gives
		\begin{align*}
			|a|+n-j-1
			&\leq r+\sum_h(r-|X_h|)+(b-c)D+\min\{b-c,|\supp a'|\}(r-D)\\
			&\qquad {}+(r-|Y_i|)+|a|-|a'|+\delta\\
			&\leq r+\sum_h(r-|X_h|)+bD+
			\bigl(1+\min\{b-c,|\supp a'|\}\bigr)(r-D).
		\end{align*}
		Since $v\notin\supp a'$ and $c\geq1$,
		\[
		1+\min\{b-c,|\supp a'|\}\leq\min\{b,|\supp a|\}.
		\]
		Since $r\geq D$, this proves the desired bound.
	\end{proof}
	
	\subsection*{Finite localization of a minimal resolution}
	
	Let $W\subseteq V$ and let $J$ be the facet ideal on $W$ given by the inclusion-minimal traces $F\cap W$. A special cycle of traces would lift to a special cycle of the original facets on the same vertices, so the traces form a forest and $D_J\leq D$. Monomial divisibility gives $JS=I:x_{V\setminus W}$ in the original ring. The exact translation
	\[
	M\longmapsto (M_{a+\one_{V\setminus W}})_{a\in\NN^V}
	\]
	keeps the monomial transitions and replaces each free shift $e$ by $(e-\one_{V\setminus W})_+$. Indeed, $e\leq a+\one_{V\setminus W}$ is the condition for the shifted free module to contribute in degree $a$. Dividing by $x_{V\setminus W}$ identifies the translation of $I$ with the extended colon. The translated resolution and invariance under polynomial extension therefore give $\reg J\leq r$.
	
	If $\Delta$ is a forest and $a$ is a signed multidegree as in Proposition~\ref{prop:2.4}, take $W=V\setminus G$, put $\beta=p|_W$ for $p=a^+$, and write $J_W$ for the projected facet ideal. Membership after inverting $G\cup F$ is tested by products of $s$ facets whose exponents are at most $p_v$ on $W\setminus F$. Replacing their projected factors by minimal traces gives the corresponding product test on $W$. Conversely, lift each minimal trace to an original facet. Equality of powers in the two forests gives
	\[
	\Gamma_a(I^{(s)})=\Gamma_\beta(J_W^{(s)}),
	\qquad |a|+|G|\leq|\beta|.
	\]
	The inequality holds because every negative coordinate is at most $-1$. If a projected facet is empty the complex is void, and an unused retained variable gives a cone whenever the complex is nonvoid. This comparison accounts for signed localization degrees without using a local-cohomology characterization of regularity for the power bound.
	
	Fix $s\geq1$, put $M=I^s$, and let $\gamma$ be the constant vector $s$. For every multidegree $a$, the transition
	\[
	M_{a\wedge\gamma}\xrightarrow{\ x^{a-a\wedge\gamma}\ } M_a
	\]
	is an isomorphism. All generator exponents are bounded by $\gamma$, so clipping $a$ leaves divisibility by those generators unchanged. The same transition is an isomorphism on every free shift bounded by $\gamma$. In a minimal homogeneous free cover of $M$ as in Section~\ref{sec:2}, degrees outside the cap need no new generators because the whole component comes from the clipped degree. In the commuting transition square, the cover and its quotient have transition isomorphisms, so the kernel inherits them. Repeating for each syzygy gives a minimal resolution $P_\bullet$ whose shifts are at most $\gamma$.
	
	For $W\ne\varnothing$ and $0\leq\beta\leq\gamma|_W$, define the complex by
	\[
	\lambda(T)_v=
	\begin{cases}
		\beta_v& v\in T,\\
		s& v\notin T,
	\end{cases}
	\qquad
	L_{W,\beta}(M)_p=\bigoplus_{\substack{T\subseteq W\\|T|=p}}M_{\lambda(T)}.
	\]
	Deleting $v\in T$ gives the coefficient map $M_{\lambda(T)}\to M_{\lambda(T\setminus\{v\})}$ by multiplication by $x_v^{s-\beta_v}$ with the simplicial deletion sign. Deletions in either order give the same monomial map and opposite signs, so the differential squares to zero. Degreewise evaluation and finite direct sums are exact, and the empty face is in chain index zero. On a free shift $e\leq\gamma$, the supported faces form a simplex on $\{v\in W:e_v\leq\beta_v\}$. Thus its homology vanishes in positive indices, and is one-dimensional in index zero precisely when every $e_v>\beta_v$ on $W$.
	
	The double complex $L_{W,\beta}(P_\bullet)$ gives
	\begin{equation}\label{eq:3}
		H_p(L_{W,\beta}(M))\cong H_p\bigl(H_0(L_{W,\beta}(P_\bullet))\bigr).
	\end{equation}
	Computing first in the resolution direction leaves $L_{W,\beta}(M)$ in resolution index zero by exactness. Computing first in the localization direction leaves just the row of its index-zero homology by the free shift calculation. Both computations converge in each total degree since the double complex is first quadrant. In particular, nonzero homology in index $p$ requires a shift in $P_p$ strictly above $\beta$ on $W$.
	
	For $M=I^s$, product membership in degree $\lambda(T)$ imposes no constraint outside $T$, where every $\lambda(T)_v=s$. On $T$ it requires a product with exponents at most $\beta_v$. Project the factors to $W$ and replace the traces by minimal traces contained in them, or lift minimal projected facets back to the original facets for the converse. This gives precisely membership of $x^\beta$ in $J^s$ after inverting $W\setminus T$. Therefore
	\[
	x^{\lambda(T)}\in I^s\quad\Longleftrightarrow\quad
	T\in\Gamma_\beta(J^{(s)})^\vee,
	\]
	using equality of powers in the projected forest. The surviving monomials realize the signed boundary on these faces. Since chain index $p$ corresponds to reduced degree $p-1$, Alexander duality and field duality turn nonzero homology in index $p$ into
	\begin{equation}\label{eq:4}
		\HH_q(\Gamma_\beta(J^{(s)}))\ne0,\qquad q=|W|-p-2.
	\end{equation}
	If $J$ is the unit ideal, its degree complex is void. If $J$ omits a variable of $W$, that variable is a cone point whenever the degree complex has a face, by the localized membership test. Thus in \cref{eq:4} the projected ideal is proper and its facets cover $W$.
	
	\begin{proof}[Proof of Theorem~\ref{thm:1}]
		For a facet $F$, any product of $s$ facet monomials dividing $x_F^s$ has every factor supported in $F$. Incomparability forces every factor to equal $x_F$. Thus $x_F^s$ is a minimal generator. Conversely, each minimal generator is a product of $s$ facets and has degree at most $sD$. In particular $\reg I^s\geq sD$. The unit ideal has $r=D=0$, so we may assume $I$ is proper.
		
		Put $B=sD+\min\{s,n+1\}(r-D)$. If a shift exceeds $B$, choose a shift $d$ in $P_p$ of maximal weight $|d|-p$, taking the largest homological position $p$ among shifts of that weight. Such a choice exists since $B\geq0$ and the shifts are bounded by $\gamma$. Take
		\[
		W=\supp d\ne\varnothing,\qquad \beta_v=d_v-1\quad(v\in W).
		\]
		The summand indexed by $d$ contributes a line to $H_0(L_{W,\beta}(P_p))$. Any other surviving shift $e$ dominates $d$, since $e_v>\beta_v$ on $W$ and $d=0$ off $W$. An outgoing component from $d$ to $e$ requires $e\leq d$ by multigrading. The only possible case is $e=d$, whose coefficient vanishes by minimality. For an incoming component from index $p+1$, if $e>d$ then
		\[
		|e|-(p+1)\geq |d|-p.
		\]
		Strict inequality violates maximal weight, and equality violates the choice of largest index. Again the case $e=d$ vanishes by minimality. Hence the line for $d$ gives a cycle whose projection annihilates all boundaries. By \cref{eq:3} and \cref{eq:4} it gives a nonzero reduced homology class in degree $q=|W|-p-2$.
		
		Lemma~\ref{lem:2.2} gives a corresponding cohomology class on $\cK(\beta,s-1)$ in degree $j=|W|-q-3$. Put $c=1+\min\{s-1,|\supp\beta|\}$. Theorem~\ref{thm:4.1} with no requirements gives
		\[
		|\beta|+q+2=|\beta|+|W|-j-1\leq c\reg J+(s-c)D_J.
		\]
		Since $1\leq c\leq\min\{s,n+1\}$, $D_J\leq D$, and $\reg J\leq r$, we obtain
		\[
		|d|-p=|\beta|+q+2
		\leq cr+(s-c)D
		\leq sD+\min\{s,n+1\}(r-D)=B.
		\]
		This contradicts the choice of $d$ and proves the stronger bound, with $B\leq sr$. If $r=D$, the lower bound gives $\reg I^s=sD$ for all $s$. If $r>D$, then for $s\geq n+2$ we have
		\[
		sr-B=(s-n-1)(r-D)>0.
		\]
		Thus equality for every $s$ requires $r=D$. Equality of the ordinary and symbolic powers transfers all conclusions to the latter.
	\end{proof}
	
	\begin{corollary}\label{cor:4.2}
		If $s\geq1$ and $N\geq sr$, then the common truncation $(I^s)_{\geq N}=(I^{(s)})_{\geq N}$ has an $N$-linear resolution. In particular, $I_{\geq r}$ has linear powers.
	\end{corollary}
	\begin{proof}
		The quotient $C=I^s/(I^s)_{\geq N}$ vanishes in total degree above $N-1$. In homological degree $i$ and total degree $m$, its Koszul complex uses only coefficients from $C_{m-i}$. Thus
		\[
		\Tor_i^S(C,\kk)_m\ne0\quad\Longrightarrow\quad C_{m-i}\ne0\quad\Longrightarrow\quad m-i\leq N-1.
		\]
		This gives $\reg C\leq N-1$, including $N=0$ when $C=0$. The truncation exact sequence gives $\reg (I^s)_{\geq N}\leq N$. A module vanishing below degree $N$ has minimal shifts of degree at least $N+i$ in position $i$. This follows by induction, since the minimal cover has no relation in the lowest total degree of its generators. Consequently all shifts of the truncation are exactly $N+i$. Equality of the ideals gives equality of their truncations.
		
		For linear powers, use $(I_{\geq r})^s=(I^s)_{\geq sr}$. Monomials on the left have degree at least $sr$. A monomial on the right has the form $u_1\cdots u_sv$ with $u_i$ minimal generators of $I$ and $\deg v\geq\sum_i(r-\deg u_i)$. Allocate variable factors of $v$ successively to obtain monomials $v_i$ with
		\[
		\prod_i v_i\mid v,\qquad \deg v_i=r-\deg u_i,
		\qquad \prod_i(u_i v_i)\in (I_{\geq r})^s.
		\]
		The last product divides the original monomial, giving the reverse inclusion. The common truncation assertion at $N=sr$ gives the required linear resolution.
	\end{proof}
	
	\begin{corollary}\label{cor:4.3}
		For every $s\geq1$ the common regularity satisfies
		\[
		sD\leq\reg I^s=\reg I^{(s)}\leq sD+\min\{s,n+1\}(r-D).
		\]
		A degree resolution of $I$ is equivalent to equality with $sr$ for infinitely many positive exponents, and to equality with $sr$ for some $s\geq n+2$. Both equivalences apply to either kind of power. Moreover, $\reg I^s/s$ and $\reg I^{(s)}/s$ tend to $D$.
	\end{corollary}
	\begin{proof}
		The estimates are those of the proof of Theorem~\ref{thm:1}. For $s\geq n+2$, the difference between $sr$ and the upper bound is $(s-n-1)(r-D)$. An infinite set of positive exponents meets this range, while $r=D$ gives equality in every exponent. After division by $s$, the excess above $D$ is bounded by $(n+1)(r-D)/s$, which tends to zero.
	\end{proof}
	
	\begin{proposition}\label{prop:4.4}
		For a proper forest facet ideal and every $s\geq1$,
		\[
		\reg I^s=\reg I^{(s)}\leq(s-1)D+\dim(S/I)+1.
		\]
	\end{proposition}
	\begin{proof}
		The proof of Theorem~\ref{thm:1} detects any positive shift of maximal weight and latest index by \cref{eq:4}. In that situation $|d|-p=|\beta|+q+2$. The nonzero class of Lemma~\ref{lem:2.2} on the projected facet complex implies that the full facet family supplies $\beta$ in $s-1$ factors. Otherwise the entire facet simplex would belong to the complex and its reduced cohomology would vanish. Thus $|\beta|\leq (s-1)D_J\leq(s-1)D$.
		
		A nonzero group in degree $q$ also needs a degree-$q$ basis face $T$ of the projected degree complex, of size $q+1$. By \cref{eq:1} it has a disjoint minimal cover, so it contains no projected facet. Viewed in $V$, it contains no original facet either, since any such facet would contain a minimal trace in $T$. Killing the variables outside $T$ therefore gives a surjection $S/I\twoheadrightarrow\kk[x_v:v\in T]$. The latter ring has dimension $q+1$. Combining the bounds gives
		\[
		|d|-p=|\beta|+q+2\leq (s-1)D+\dim(S/I)+1.
		\]
		The right side is nonnegative, so any shift exceeding it would be detected by the maximal weight argument. The proposition gives the forest specialization of the general symbolic power estimate of Hien and Trung \cite{HienTrung}.
	\end{proof}
	
	\section{Componentwise linearity and linear quotients}\label{sec:5}
	
	For a monomial ideal $L$, let $L_{\langle d\rangle}$ be generated by its monomials of degree $d$, and $L[d]$ by its squarefree monomials of degree $d$. A $d$-linear resolution has all minimal shifts in position $i$ of total degree $d+i$. The ideal is \emph{componentwise linear} if every nonzero $L_{\langle d\rangle}$ has a $d$-linear resolution \cite{HerzogHibi1999}. It has \emph{linear quotients} if its minimal monomial generators admit an order in which each colon of the preceding generators by the next one is generated by variables. An empty colon generating set gives the zero ideal.
	
	A monomial generator order has linear quotients precisely when every earlier generator $u$ and current generator $v$ admit an earlier generator $w$ satisfying
	\[
	\frac{w}{\gcd(w,v)}=x_j\quad\text{and}\quad x_j\mid\frac{u}{\gcd(u,v)}
	\]
	for some variable $x_j$. The colon is generated by the ratios of the preceding generators at $v$. A variable belonging to the colon must itself be one of those ratios, since no ratio of distinct minimal generators equals $1$.
	
	For the squarefree part of $L$, retain the order of its squarefree minimal generators (cf.~\cite{JZ}). For retained $u,v$, a witness $w$ divides $x_jv$, where $x_j\mid u/\gcd(u,v)$. Thus $x_j$ is outside the support of $v$, and $w$ is squarefree and retained.
	
	For an ordinary degree component, assign each monomial to the block of its earliest original divisor. Order by block first, then by decreasing lexicographic order. In exponent notation, let $a$ precede $b$ in different blocks, with earliest divisors $A,B$, respectively. The original order gives a generator $C$ before $B$ with $C\leq B+\one_j$ and $B_j<A_j$. If $b_j>B_j$ then $C\leq b$, contrary to the choice of $B$. Thus
	\[
	C\leq b+\one_j,\qquad b_j=B_j<A_j\leq a_j.
	\]
	Also $|C|\leq|B|$, since the only larger possibility $C=B+\one_j$ contradicts minimality. Extend $C$ to a degree-$|b|$ exponent $c\leq b+\one_j$ by adding available variable factors. Its earliest divisor precedes $B$, and its excess over $b$ is one in coordinate $j$, so $c$ supplies the required ratio.
	
	If $a,b$ are in the same block, take their first differing coordinate $j$. Then $a_j>b_j$, and equal total degrees give a later coordinate $i$ with $b_i>a_i$. The exponent
	\[
	c=b-\one_i+\one_j\geq B
	\]
	still dominates their common divisor and precedes $b$, giving the same ratio test. Taking the squarefree part of the degree component gives $L[d]$.
	
	If the generators of an ideal with linear quotients all have degree $d$, its generator filtration has successive quotients $\bigl(S/(x_j:j\in Y)\bigr)(-d)$ for the corresponding sets $Y$ of colon variables. The unshifted quotients have regularity zero by the Koszul resolutions on those variables. The extension inequality gives regularity at most $d$ for the ideal, and minimality then gives a $d$-linear resolution. In particular the first syzygies are generated in degree $d+1$.
	
	\begin{theorem}\label{thm:5.1}
		For the facet ideal of a nonempty simplicial forest, the following are equivalent.
		\begin{enumerate}
			\item $I$ has linear quotients.
			\item Every nonzero $I_{\langle d\rangle}$ has linear quotients.
			\item $I$ is componentwise linear.
			\item For each facet size $d$, the first syzygies of $I_{\langle d\rangle}$ are generated in degree $d+1$.
		\end{enumerate}
		The conditions remain equivalent with $I[d]$ in place of $I_{\langle d\rangle}$ in \textup{(2)} and \textup{(4)}, individually or together.
	\end{theorem}
	
	\begin{proof}
		Inheritance gives $(1)\Rightarrow(2)$ for either choice of component. For ordinary components, the linear resolution argument gives $(2)\Rightarrow(3)\Rightarrow(4)$. For squarefree components, the same equidegree argument gives $(2)\Rightarrow(4)$ directly.
		
		We derive a facet exchange condition from either first syzygy hypothesis. In an ideal generated in degree $d$, fix a minimal generator $f$ and let $J$ be generated by the others. The image of the first syzygy module under projection to the coefficient of $f$ is $J:f$, since a coefficient $h$ occurs there exactly when $hf\in J$. If first syzygies are generated in degree $d+1$, then $J:f$ is generated by linear forms. Since membership in a monomial ideal is termwise, this colon is generated by variables.
		
		Take distinct facets $F,G$ with $|G|\leq|F|=d$. Choose $T\subseteq F\setminus G$ with $|T|=d-|G|$. Both $x_F$ and $x_Gx_T$ are distinct squarefree generators of the degree-$d$ component, and
		\[
		\frac{x_Gx_T}{\gcd(x_Gx_T,x_F)}=x_{G\setminus F}.
		\]
		In the colon at $x_F$, a variable dividing this ratio must occur as the ratio of some other generator. Thus there are $y\in G\setminus F$ and a degree-$d$ monomial $u\ne x_F$ with $u\mid x_yx_F$. A facet $H$ dividing $u$ must differ from $F$ and use $y$. We obtain an exchange witness $H$ for the pair $F,G$ with
		\begin{equation}\label{eq:5}
			|H|\leq|F|,\qquad H\setminus F=\{y\}\subseteq G\setminus F.
		\end{equation}
		The two input generators are available in the squarefree component, so the argument works there as well.
		
		We show that \cref{eq:5} gives a largest facet with a private vertex when all facets are nonempty. First, if $H\setminus F=\{y\}$ and $y\in G$, then
		\[
		G\cap F\subseteq H\cap F.
		\]
		Indeed, if $u\in(G\cap F)\setminus H$, incomparability of $H$ and $G$ gives $v\in(H\cap F)\setminus G$. The vertices $u,v,y$ give a special cycle on $F,H,G$. In particular, for fixed $F,y$, two singleton exterior witnesses would have the same trace and hence the same vertex set.
		
		Join the facets of size $D$ when they intersect in $D-1$ vertices, and fix a component $\mathcal A$. If $\mathcal A=\{F\}$, every singleton exterior witness relative to $F$ has size below $D$. Suppose two such witnesses $A,B$ have incomparable traces on $F$. Write $A\setminus F=\{a\}$ and $B\setminus F=\{b\}$, where $a\ne b$ by uniqueness. A facet of size below $D$ in $A\cup B$ must meet $\{a,b\}$, by incomparability with $F$. If it contains just one of these vertices, it is $A$ or $B$ by uniqueness. If a facet $H$ contains both, the trace inclusion gives
		\[
		H\cap F\subseteq A\cap B\cap F.
		\]
		A vertex from each trace difference, together with $a,b$, then gives a special cycle of length four on $F,A,H,B$. Thus the only facets of size below $D$ in $A\cup B$ are $A,B$. But $|A\setminus B|,|B\setminus A|\geq2$, so exchange with the larger facet first requires a third facet of size below $D$ in their union. The contradiction proves nesting. If other facets exist, exchange supplies a witness for each $G\ne F$, and the trace inclusion puts $G\cap F$ inside the largest witness trace. A vertex outside that proper trace is private. If $F$ is the only facet, any of its vertices is private.
		
		Suppose $\mathcal A$ has at least two facets. In a join tree, every facet along the path between two ridge neighbours contains their common ridge. By incomparability it properly contains that ridge, so it has size $D$. Two consecutive facets on the path share the ridge and are distinct, hence are themselves ridge neighbours. Since the ridge graph on $\mathcal A$ is connected, the union of these paths is the subtree of the join tree induced by $\mathcal A$. Every edge of this subtree joins ridge neighbours. Put $W=\bigcup_{F\in\mathcal A}F$. An exterior facet meets $W$ only in its attachment facet in $\mathcal A$, because the facets containing a given vertex form a connected subtree. The same property shows that exterior facets attached to distinct nodes cannot share a vertex outside $W$.
		
		Choose two leaves $F_1,F_2$ of this subtree. The subtree neighbour of $F_i$ meets $F_i$ in exactly $D-1$ vertices. Let $v_i$ be the unique vertex of $F_i$ outside this neighbour. The facets containing $v_i$ form a connected subtree of the join tree, so $v_i$ belongs to no other facet of $\mathcal A$. Suppose both $v_i$ occur in exterior facets. Apply exchange with $F_i$ first and such an exterior facet second. The trace inclusion forces the resulting witness $A_i$ to contain $v_i$. An equal-size witness would be a ridge neighbour in $\mathcal A$, so $|A_i|<D$. The witness attaches to $F_i$ because it contains $v_i$. Writing $A_i\setminus F_i=\{a_i\}$, we have
		\[
		A_i\cap W\subseteq F_i,\qquad a_i\notin W,\qquad
		\{v_i,a_i\}\subseteq A_i\setminus A_{3-i}\quad(i=1,2).
		\]
		The last inclusion uses the distinct attachments, which forbid a shared vertex outside $W$.
		
		A facet of size below $D$ in $A_1\cup A_2$ must use $a_1$ or $a_2$. Otherwise it lies in $W$ and is contained in its attachment facet, contrary to incomparability, or is already in $\mathcal A$ and has size $D$. A facet using $a_i$ attaches to $F_i$, so it omits $a_{3-i}$ and its only exterior vertex relative to $F_i$ is $a_i$. By uniqueness it is $A_i$. Now exchange between the two witnesses requires a third facet in their union, since each difference contains at least two vertices. This contradiction shows that one of the $v_i$ is private in the full forest.
		
		Delete a largest facet $F$ with a private vertex. The deletion is a forest, and it still satisfies exchange. Indeed, an exchange witness is contained in the union of the two facets under consideration, so it cannot contain the private vertex of the deleted facet. By induction the deletion ideal $J$ has linear quotients. Since $F$ is largest, exchange for $F$ and each remaining $G$ shows that
		\[
		J:x_F=(x_{G\setminus F}:G\in\cF,\ G\ne F)
		\]
		is generated by the variable ratios among these generators. Append $x_F$ to the deletion order to obtain linear quotients for $I$. The empty deletion has an empty order, and the unit ideal has a one-generator order. Thus either version of $(4)$ gives $(1)$. Together with the forward implications, this makes each choice of $(2)$ and each choice of $(4)$ equivalent to $(1)$ and $(3)$.
	\end{proof}
	
	\begin{corollary}\label{cor:5.2}
		For the facet ideal of a nonempty simplicial forest, the following conditions are equivalent.
		\begin{enumerate}
			\item $I$ is componentwise linear.
			\item $I^s$ has linear quotients for every $s\geq1$.
			\item $I^s$ is componentwise linear for some $s\geq1$.
			\item For some $s\geq1$, every facet size $d$ gives a degree component $(I^s)_{\langle sd\rangle}$ with first syzygies generated in degree $sd+1$.
			\item $I^s$ has linear quotients for some $s\geq1$.
		\end{enumerate}
		The same equivalences hold for symbolic powers. Under these conditions the squarefree part of each positive power has linear quotients when it is nonzero.
	\end{corollary}
	
	\begin{proof}
		Assume $(1)$. By Theorem~\ref{thm:5.1} we have exchange. Use its deletion induction with a largest private facet $F$, its monomial $f=x_F$, and deletion ideal $J$. The unit and principal cases have a single generator in every power. Otherwise put
		\[
		Y=\{y:H_y\setminus F=\{y\}\text{ for some facet }H_y\text{ of }J\}.
		\]
		Exchange shows that every facet of $J$ meets $Y$. Suppose a facet $G$ contains distinct $y,z\in Y$, and put $A_y=H_y\cap F$ and $A_z=H_z\cap F$. The trace property gives $G\cap F\subseteq A_y\cap A_z$. If, say, $A_y\subseteq A_z$, incomparability of $H_y,G$ gives $a\in A_y\setminus G$. The facets $H_y,H_z,G$ then form a special cycle on $a,y,z$. If $A_y$ and $A_z$ are incomparable, take one vertex in each trace difference. Those vertices and $y,z$ give a special cycle on $F,H_y,G,H_z$. It follows that each facet of $J$ meets $Y$ exactly once.
		
		The products $f^j u$ for $0\leq j\leq s$ and $u$ a minimal generator of $J^{s-j}$ generate $I^s$. Indeed, group the factors equal to $f$ in each product of $s$ facets and take a minimal divisor in the remaining power. At a private vertex $v$ of $F$, and on the variables of $Y$, respectively, their degrees are
		\[
		\deg_{x_v}(f^ju)=j,\qquad \deg_Y(f^ju)=s-j,
		\]
		where $\deg_Y$ denotes the sum of the exponents on $Y$. The two degrees force equality of the indices for any divisibility among these products. Within one block minimality follows from that of $u$. Hence the products are precisely the minimal generators.
		
		Order the blocks by increasing $j$, using the induction order of $J^{s-j}$ within block $j$. Multiplication by $f^j$ preserves ratios within that block. A generator from an earlier block has larger $Y$-degree, so its ratio at $f^j u$ is divisible by $x_y$ for some $y\in Y$. Since $x_{H_y}u\in J^{s-j+1}$, take a minimal generator $u'$ of that power dividing $x_{H_y}u$. Then
		\[
		f^{j-1}u'\mid f^{j-1}x_{H_y}u\mid x_y f^ju .
		\]
		The generator $f^{j-1}u'$ lies in the preceding block, so by minimality its ratio at $f^ju$ is $x_y$. Hence the required colon ideals are generated by variables, proving $(2)$.
		
		For the remaining forward implications, $(2)\Rightarrow(5)$ by choosing a positive exponent. Linear quotients at that exponent give componentwise linearity and hence the indicated first syzygies, so $(5)\Rightarrow(3)\Rightarrow(4)$. To deduce $(1)$ from $(4)$, let $|G|\leq|F|=d$, $G\ne F$, and choose $T\subseteq F\setminus G$ of size $d-|G|$. In the degree-$sd$ component, the ratio of $x_F^{s-1}x_Gx_T$ at $x_F^s$ is
		\[
		\frac{x_F^{s-1}x_Gx_T}{\gcd(x_F^{s-1}x_Gx_T,x_F^s)}=x_{G\setminus F}.
		\]
		The coefficient projection from the first syzygies supplies $y\in G\setminus F$ and a degree-$sd$ monomial $u\ne x_F^s$ dividing $x_yx_F^s$. In a product of $s$ facets dividing $u$, each factor different from $F$ must use $y$, whose exponent is at most one. There must be one such factor, since otherwise $x_F^s$ divides $u$ and the degrees agree. For this factor $H$,
		\[
		H\setminus F=\{y\},\qquad (s-1)d+|H|\leq sd,\qquad |H|\leq d .
		\]
		The exchange condition follows, and Theorem~\ref{thm:5.1} gives $(1)$. The implications establish all five equivalences. Equality of the powers gives the symbolic version. Retaining the squarefree generators in a linear quotient order proves the squarefree assertion.
	\end{proof}
	
	In the pure case, the tested degree-$sD$ component is the entire power, since all minimal generators have degree $sD$. Thus the criterion also characterizes a linear resolution of one, or of every, positive power in the pure case \cite{Zheng,KK}. For nonpure trees Theorem~\ref{thm:5.1} gives the componentwise linearity and linear quotient equivalence without a restriction on repeated facet sizes, addressing the forest case of the questions in \cite{MittalSaloni}. The squarefree part of an ordinary or symbolic power is generated by products of $s$ pairwise disjoint facets. A squarefree monomial in the power has a dividing product of $s$ facets, and a repeated vertex in that product would give an exponent at least two. Conversely every such product is squarefree and belongs to the power.
	
	\begin{proposition}\label{prop:5.3}
		Let $J(\Delta)=\bigcap_{F\in\cF}(x_v:v\in F)$ be the cover ideal of a simplicial forest. Its ordinary and symbolic powers agree and have linear quotients for every $s\geq1$. If the facets are partitioned into families on pairwise disjoint vertex sets, the cover powers factor as the product of the corresponding cover powers. In particular this applies to connected components when the facets are nonempty.
	\end{proposition}
	
	\begin{proof}
		A monomial belongs to $J(\Delta)$ exactly when its support contains a cover, so minimal generators correspond to minimal covers. The facet primes are incomparable and are precisely the minimal primes of the intersection. Any prime containing their intersection must contain one of the factors. Otherwise a product of elements chosen from those factors outside the prime would lie inside it. Hence the symbolic power is determined by
		\[
		x^b\in J(\Delta)^{(s)}\quad\Longleftrightarrow\quad
		\sum_{v\in F}b_v\geq s\quad\text{for every }F\in\cF.
		\]
		
		For varying nonnegative integral demands $m_F$, call $b\in\NN^V$ feasible if $\sum_{u\in F}b_u\geq m_F$ for every facet $F$. Repeatedly remove a nest point from the current traces and rank vertices in order of removal. The traces through each vertex are nested on the remaining vertices at its step. Order the minimal feasible exponents by increasing lexicographic order. For $a$ earlier than $b$, let $v$ be their first differing coordinate, so $a_v<b_v$. There is a tight facet through $v$ for $b$, since otherwise $b_v$ could be decreased. Among these tight facets choose $F$ with smallest trace on the vertices from $v$ onward. By feasibility of $a$, tightness of $b$ on $F$, and equality at the earlier coordinates,
		\[
		\sum_{\substack{u\in F\\u>v}}(a_u-b_u)\geq b_v-a_v>0.
		\]
		Choose a later $u$ on this trace with $a_u>b_u$. Every tight facet through $v$ contains $u$ by nesting, and a nontight facet through $v$ can lose one unit. Thus $b-\one_v+\one_u$ is feasible. Choose a minimal feasible exponent $c\leq b-\one_v+\one_u$. It precedes $b$ because $c_v<b_v$ and no earlier coordinate increases. Its only possible excess above $b$ is one in coordinate $u$, and it must have this excess by minimality of $b$. Hence
		\[
		\frac{x^c}{\gcd(x^c,x^b)}=x_u
		\qquad\text{and}\qquad
		x_u\mid\frac{x^a}{\gcd(x^a,x^b)},
		\]
		which gives linear quotients.
		
		For equality of powers, assign to each vertex a set of at most $b_v$ colors from $\{1,\ldots,s\}$ so that each facet $F$ uses exactly $\min\{s,\sum_{v\in F}b_v\}$ colors. Process the vertices in reverse nest order. When adding a vertex $v$, the sets of colors already used on its incident traces are nested. Take one color outside the largest proper set, if there is one. This raises the count of every proper set by one, leaves full sets unchanged, and preserves nesting. Repeat at most $b_v$ times, stopping if all incident sets are full. Thus after processing a set $P$ of vertices, each facet $F$ uses $\min\{s,\sum_{u\in F\cap P}b_u\}$ colors, starting with zero colors when $P=\varnothing$. For a feasible $b$ with uniform demand $s$, each color class meets every facet, and the product of its $s$ cover monomials divides $x^b$. This gives membership in the ordinary power. The converse follows from the inclusions in the variable primes. An empty facet makes the uniform positive demand infeasible and gives the zero ideal with its empty generator order.
		
		For a partition on disjoint vertex sets, the demand tests on each set use only its own coordinates. A feasible exponent splits into feasible exponents for the factors, allocating any unused coordinates arbitrarily. Conversely their sum is feasible for the full family. This proves the product formula. For the nonzero component powers, the lexicographic product of component generator orders also gives linear quotients. Indeed, a product preceding the current product first differs in one component, where a variable witness can be taken while leaving all other components fixed. Its ratio divides the full earlier ratio because the supports are disjoint.
	\end{proof}
	
	\paragraph{Integral closure.}
	Let $P$ be a prime generated by variables. Lowest total degree in those variables is additive on nonzero products. In an integral equation of degree $m$ over $P^s$ for a nonzero polynomial of lowest degree $d<s$, the monic summand has lowest degree $md$. Each other nonzero summand has lowest degree at least $si+(m-i)d>md$ for its index $1\leq i\leq m$. This precludes cancellation, so $P^s$ is integrally closed. Each symbolic power of $I$ or $J$ is an intersection of such ideals. A polynomial integral over the intersection is integral over each factor and therefore belongs to the intersection.
	
	\section{Equality at the square and codimension-one counterexamples}\label{sec:6}
	
	Use $\rho(Q)=\reg(S/Q)$ for a proper ideal. Write $S=R[x]$, let $J$ be a monomial ideal of $R$ extended to $S$ where needed, and take $f=xg\notin J$ with $g$ a monomial in $R$. The coefficient isomorphism of Section~\ref{sec:3} gives
	\[
	(J+(f))/x(J+(f))\cong J\oplus (R/(J:g))(-\deg f)
	\]
	over the polynomial ring $R$ without $x$. Indeed, the linear slice is the image of $(g)$ in $R/J$, shifted by one, and multiplication by $g$ identifies this image with $R/(J:g)$ shifted by $\deg g$. The variable $x$ is regular on the ideal, and $J:f$ is the extension of $J:g$. Thus
	\begin{equation}\label{eq:6}
		\reg(J+(f))=\max\{\reg J,\deg f+\rho(J:f)\}.
	\end{equation}
	For a monomial $f$ and a monomial ideal $J$ with minimal generating set $\mathcal G(J)$,
	\[
	J:f=\left(\frac{u}{\gcd(u,f)}:u\in\mathcal G(J)\right).
	\]
	Indeed, $u\mid mf$ if and only if $u/\gcd(u,f)\mid m$. Quotienting by a variable generator absent from the remaining supports preserves regularity when the remaining quotient is taken over the smaller ring. The Koszul resolution on those variable generators tensored with a minimal resolution in the other variables gives a minimal resolution and leaves the shift weights unchanged. We also use the multiplication sequence
	\[
	0\longrightarrow S/(Q:x)(-1)
	\xrightarrow{\,x\,} S/Q\longrightarrow S/(Q+(x))\longrightarrow 0.
	\]
	
	For a monomial ideal $L$ and exponent $d$, the \emph{upper Koszul complex} has faces $T\subseteq\supp d$ for which $x^{d-\one_T}\in L$. In multidegree $d$ these faces give a basis for the Koszul complex of $L$ on the variables. Deleting a vertex of $T$ multiplies the coefficient by that variable and corresponds to the signed simplicial face map. Thus reduced homology in degree $q$ is $\Tor_{q+1}^S(L,\kk)_d$ \cite[Theorem~1.34]{MS-Koszul}. In particular, suppose $F,G$ are the only facets contained in $F\cup G$. At degree $\one_{F\cup G}$ the upper Koszul complex of $I$ consists of the two simplices on $F\setminus G$ and $G\setminus F$. Both have vertices and have only the empty face in common. It follows by augmented Mayer--Vietoris that the first Tor has a class of weight $|F\cup G|-1$.
	
	Equality $\reg I^2=2\reg I$ need not imply that $I$ has a degree resolution, as the following example shows.
	
	\begin{example}\label{ex:6.1}
		Let $I=(ab,acd,aef,bgh,bij)$. Then $I$ is the
		facet ideal of a simplicial forest with
		\[
		D=3<\reg I=4,\qquad
		\reg I^2=\reg I^{(2)}=8=2\reg I.
		\]
		Thus $I$ has no degree resolution, although
		$\reg I^2=2\reg I$.
	\end{example}
	
	\begin{proof}
		Delete $acd,aef,bgh,bij$ in that order, leaving $ab$. Each deleted facet has a private pair of vertices and its traces on later facets are nested. In every subfamily the earliest member has a joint when another member exists, by choosing a largest trace. This proves the forest property. The first two colons are $(b,ef)$ and $(b)$. The first has quotient regularity one by killing $b$ and using the principal resolution of $(ef)$, and the second has quotient regularity zero. The last three generators give $b(a,gh,ij)$. In the ring without $b$, the quotient by $(a,gh,ij)$ has regularity two: after killing $a$, the two disjoint quadratics form a regular sequence and the Koszul shifts have weights $0,1,2$. Hence the ideal $(a,gh,ij)$ has regularity three and its multiple by $b$ has regularity four. Using \cref{eq:6} at $aef$ and $acd$ gives regularity four for $I$. Independently, the pair of facets $bgh,bij$ gives a first Tor class of weight four by the two-simplex test.
		
		For the square, set $\alpha=\one_{\{a,b\}}$. A contributing minimal cover meets $ab$ and has weight at $\alpha$ less than two, so it contains exactly one of $a,b$. If it contains $a$, it must meet $gh$ and $ij$. Those choices together with $a$ already cover every facet. The case of $b$ uses $cd$ and $ef$ in the same way. By minimality the possibilities are therefore
		\[
		\{a,u,v\},\quad u\in\{g,h\},\ v\in\{i,j\},
		\qquad
		\{b,u,v\},\quad u\in\{c,d\},\ v\in\{e,f\}.
		\]
		All eight covers are minimal since each chosen vertex is alone in the cover on some facet. By \cref{eq:1} the complements of the two groups of covers generate two cones, with apices $b$ and $a$, respectively.
		
		Their intersection consists of the faces avoiding both apices and omitting at least one vertex from each of the four pairs $cd,ef,gh,ij$. Start with the complex consisting only of the empty face. At each step adjoining a pair of new vertices, with at most one member of the pair allowed in a face, gives a union of two cones whose intersection is the preceding complex. Augmented Mayer--Vietoris shifts its nonzero reduced group up one degree. After four steps the intersection has nonzero homology in degree three. A fifth application to the two Takayama cones gives $\HH_4(\Gamma_\alpha(I^{(2)}))\ne0$. The signed Takayama comparison in Proposition~\ref{prop:2.4}, with empty negative support, identifies the corresponding nonzero reduced cohomology class with a nonzero class in $H^5_{\mm}(S/I^{(2)})_\alpha$.
		
		For the regularity lower bound take $W=V$, $s=2$, and $\beta=\alpha$ in \cref{eq:3}. Alexander duality and the localized chain identification give nonzero homology in index $p=10-4-2=4$. Hence some shift $e$ in position $4$ satisfies $e_v>\alpha_v$ for every vertex, giving
		\[
		\reg I^2\geq |e|-4\geq |\alpha|+10-4=8.
		\]
		Theorem~\ref{thm:1} gives the matching upper bound and equality of ordinary and symbolic regularities. Since $r=4>D$, the ideal has no degree resolution.
	\end{proof}
	
	Conjecture~4.10 of Kumar and Kumar~\cite{KK} asserts that the facet ideal $I(\Delta)$ of every $d$-dimensional simplicial tree connected in codimension one satisfies
	\[
	\reg I(\Delta)^s
	\le (d+1)(s-1)+\reg I(\Delta)
	\]
	for all $s\ge1$. The following pure trees disprove this bound for every $s\ge2$ in each dimension $d\ge2$.
	
	\begin{samepage}
		\begin{example}\label{ex:6.2}
			For every $D\geq3$ there is a pure $(D-1)$-dimensional simplicial tree connected in codimension one, with facet ideal $I_D$, such that $\reg I_D=D+2$ and
			\[
			\reg I_D^s=\reg I_D^{(s)}\geq Ds+3>(s-1)D+\reg I_D
			\qquad(s\geq2).
			\]
		\end{example}
	\end{samepage}
	\begin{proof}
		For $D=3$, take the facets in the order
		\[
		ap_1q_1,\quad aup_1,\quad bp_2q_2,\quad bvp_2,\quad
		abu,\quad abv,\quad abc,\quad acw,\quad cwp_3,\quad cp_3q_3 .
		\]
		The facet $ap_1q_1$ meets $aup_1$ in $\{a,p_1\}$, and its other nonempty traces on later facets are $\{a\}$. In turn, $aup_1$ meets $abu$ in $\{a,u\}$ and shares only $a$ with any other later facet that it meets. The same pattern holds for $bp_2q_2$ and $bvp_2$. Their largest traces are $\{b,p_2\}$ on $bvp_2$ and $\{b,v\}$ on $abv$, respectively, and all other nonempty later traces are $\{b\}$.
		
		Both $abu$ and $abv$ have nonempty later traces $\{a\}$ and $\{a,b\}$. Toward the end of the order, $abc$ meets $acw$ in $\{a,c\}$ and the last two facets in $\{c\}$. The traces of $acw$ on those last two facets are $\{c,w\}$ and $\{c\}$, respectively, and the two facets themselves meet in $\{c,p_3\}$.
		
		In any subfamily with at least two facets, the earliest facet thus has nested traces on the other facets. A facet with largest trace is its joint. This proves the forest property. The paths
		\[
		\begin{gathered}
			abc,abu,aup_1,ap_1q_1,\quad abc,abv,bvp_2,bp_2q_2,\\
			abc,acw,cwp_3,cp_3q_3
		\end{gathered}
		\]
		all start at $abc$ and together include every facet. Consecutive facets meet in two vertices, so their ridge adjacencies connect the pure forest in codimension one.
		
		To compute the deletion colon by a facet monomial $f$, let $J$ be the ideal generated by the later monomials. Divide each generator of $J$ by its gcd with $f$ and discard multiples of other generators. For $ap_1q_1$ and $bp_2q_2$ this gives, respectively,
		\[
		Q_1=(u)+b(c,v,p_2q_2)+c(w,p_3q_3),\qquad
		Q_3=(v)+a(c,u)+cp_3(w,q_3).
		\]
		The same monomial calculation for the colon by $b$ and the sum with $(b)$ gives
		\[
		Q_1:b=(c,u,v,p_2q_2),\qquad Q_1+(b)=(b,u,cw,cp_3q_3).
		\]
		After killing the variable generators, the first quotient is by the principal quadratic $p_2q_2$ and has regularity one. For the second quotient the remaining ideal is $c(w,p_3q_3)$. The Koszul resolution on $w,p_3q_3$ gives $\reg(w,p_3q_3)=2$, and multiplication by $c$ raises the ideal regularity to three. The second quotient therefore has regularity two.
		
		For $Q_3$, the corresponding calculation with $a$ gives
		\[
		Q_3:a=(c,u,v),\qquad Q_3+(a)=(a,v,cp_3w,cp_3q_3).
		\]
		The first quotient has regularity zero. Killing $a,v$ in the second leaves the ideal $cp_3(w,q_3)$, whose regularity is three since $(w,q_3)$ has regularity one and the monomial shift has degree two. Thus the second quotient has regularity two. The multiplication sequence bounds $\rho(Q_1)$ by $\max\{1+1,2\}=2$ and $\rho(Q_3)$ by $\max\{0+1,2\}=2$. Each ideal has a cubic minimal generator, $bp_2q_2$ in $Q_1$ and $cp_3q_3$ in $Q_3$, so both quotient regularities equal two.
		
		The colons for $aup_1$ and $bvp_2$ are $(b,cw,cp_3q_3)$ and $(a,cwp_3,cp_3q_3)$. Killing $b$ and $a$, respectively, leaves the same ideals $c(w,p_3q_3)$ and $cp_3(w,q_3)$, so both quotient regularities are two. The colons for $abu$ and $abv$ are $(v,c)$ and $(c)$, each of quotient regularity zero. For $abc$ the colon is $(w,p_3q_3)$, of quotient regularity one by the computation above. The last two deletions, $acw$ and $cwp_3$, give colons $(p_3)$ and $(q_3)$, again of quotient regularity zero.
		
		In order, the variables $q_1,p_1,q_2,p_2,u,v,b,a,w$ are private in the respective suffixes at the nine deletions. Starting with the principal ideal of the last cubic, \cref{eq:6} takes the maximum of three and the values $3+\rho(J:f)$ for these deletions. The largest colon quotient regularity is two, giving $\reg I_3=5$. The pair $ap_1q_1,bp_2q_2$ also gives the lower bound five by the two-simplex test.
		
		For $s\geq2$ put $x^{\gamma_s}=(abc)^s\prod_{i=1}^3p_iq_i$, $C=\{a,b,c\}$, $P_i=\{p_i,q_i\}$, and $(a_1,a_2,a_3)=(a,b,c)$. The only generators supported in this multidegree are $abc$ and the three outer facets $a_ix_{P_i}$. A product $u$ of $s$ such generators dividing $x^{\gamma_s}$ contributes the simplex on $\supp(x^{\gamma_s}/u)$ to the upper Koszul complex. The central product contributes $K_0$, the simplex on the six pair vertices. All other products give a union $K_1$ of six simplices. Three omit $a_i$ and $P_i$ from the support, and three have vertex sets $C\cup P_i$. To verify this, with a single outer index $i$, that outer factor occurs once, so $a_i$ and the pair $P_i$ are exhausted and all other vertices remain. With two outer indices, both pairs are exhausted and all core vertices remain. These two cases give the six simplices, since $s=2$ already allows two distinct outer factors. With three outer indices the support is contained in $C$, already included.
		
		In the nerve of $K_1$'s cover, a subfamily containing all three simplices of the first kind has empty geometric intersection. Otherwise some $a_i$ is present in every selected simplex, and remains present on adjoining any fixed simplex of the second kind. The nerve is a cone, so $K_1$ has zero reduced homology. The intersection with $K_0$ is covered by the three simplices on the unions of two pairs. Their pairwise intersections have vertices and their triple intersection has none. Its nerve is the triangle boundary and has nonzero $\HH_1$, as the sum of the cyclically oriented edges is a nonzero cycle and there are no triangles. Since $K_0$ is also acyclic, Mayer--Vietoris gives nonzero $\HH_2(K_0\cup K_1)$. The Koszul identification gives $\Tor_3^S(I_3^s,\kk)_{\gamma_s}\ne0$, so $\reg I_3^s\geq 3s+3$.
		
		Adjoin $D-3$ fresh common vertices to every facet. The leaf and joint inclusions persist after adjoining the common set, and the paths above now share ridges of size $D-1$. Thus the enlarged forest is a pure tree of the asserted dimension. If $z$ is the product of the fresh variables, then $I_D^s=z^s I_3^s$ after polynomial extension. Extension preserves shifts, and multiplication by $z^s$ gives the degree shift $s(D-3)$ on the extended ideal. Hence $\reg I_D=5+D-3=D+2$ and $\reg I_D^s\geq 3s+3+s(D-3)=Ds+3$. The proposed bound is $Ds+2$. Equality of ordinary and symbolic powers completes the example.
	\end{proof}
	
	\medskip
	\noindent\textbf{Formal verification.}
	All numbered results in this paper have been formalized and verified in Lean~4 using Mathlib.

\end{document}